\documentclass[11pt,reqno]{amsart}
\usepackage[T1]{fontenc}
\usepackage[utf8]{inputenc}
\usepackage{amsmath,amssymb,amsthm,mathtools}
\usepackage{enumitem}
\usepackage[margin=1.1in]{geometry}
\usepackage[hidelinks]{hyperref}

\newtheorem{theorem}{Theorem}[section]
\newtheorem{lemma}[theorem]{Lemma}
\newtheorem{proposition}[theorem]{Proposition}
\newtheorem{mainthm}{Theorem}

\newtheorem{maincor}[mainthm]{Corollary}
\theoremstyle{definition}
\newtheorem{definition}[theorem]{Definition}
\newtheorem{question}[theorem]{Question}
\theoremstyle{remark}
\newtheorem{remark}[theorem]{Remark}

\newcommand{\N}{\mathbb{N}}
\newcommand{\Z}{\mathbb{Z}}
\newcommand{\Q}{\mathbb{Q}}
\newcommand{\R}{\mathbb{R}}
\newcommand{\C}{\mathbb{C}}
\newcommand{\F}{\mathbb{F}}
\newcommand{\cF}{\mathcal{F}}
\newcommand{\cB}{\mathcal{B}}
\newcommand{\cC}{\mathcal{C}}
\newcommand{\cD}{\mathcal{D}}
\newcommand{\cE}{\mathcal{E}}
\newcommand{\cG}{\mathcal{G}}
\newcommand{\cH}{\mathcal{H}}
\newcommand{\cK}{\mathcal{K}}
\newcommand{\cR}{\mathcal{R}}
\newcommand{\eps}{\varepsilon}
\newcommand{\Zp}{\Z[1/p]}
\newcommand{\Zpi}{\Z(p^\infty)}
\newcommand{\CS}{\textup{(CS)}}
\newcommand{\ip}[2]{\langle #1,#2\rangle}
\newcommand{\norm}[1]{\lVert #1\rVert}
\newcommand{\abs}[1]{\lvert #1\rvert}
\newcommand{\Wl}{W_{<}}
\DeclareMathOperator{\FU}{FU}
\DeclareMathOperator{\Ran}{Ran}
\DeclareMathOperator{\Sub}{Sub}
\DeclareMathOperator{\re}{Re}
\DeclareMathOperator*{\IPlim}{IP-lim}
\DeclareMathOperator*{\WOTlim}{WOT-IP-lim}
\DeclareMathOperator*{\wlim}{w-IP-lim}

\begin{document}

\title[Khintchine recurrence beyond finite generation]{Khintchine recurrence along VIP-systems beyond finite generation}

\author{Dibyendu De}
\address{Department of Mathematics, University of Kalyani, Kalyani, Nadia-741235, West Bengal, India}
\email{dibyendude@klyuniv.ac.in}

\author{Md Mursalim Saikh}
\address{Department of Mathematics, University of Kalyani, Kalyani, Nadia-741235, West Bengal, India}
\email{mdmsaikh2016@gmail.com}


\begin{abstract}
Let $v$ be a VIP-system in an abelian group of unitary operators. If the derived group of $v$ is finitely generated, then weak IP-limits along $v$ are orthogonal projections, and Khintchine's recurrence theorem holds along $v$ with IP$^*$ sets of return times. We show that finite generation can be replaced by the weaker hypothesis that the derived group is minimax, that is, has a finite series with cyclic or quasicyclic factors. As an application we obtain IP$^*$ Khintchine recurrence for polynomials over every commutative ring whose additive group is minimax, for instance $\mathcal O_K[1/m]$ for a number field $K$; already over $\mathbb Z[1/p]$ the systems involved need not have finitely generated derived groups along any IP-ring. In the proof, the ascending chain condition is replaced by a spectral measure on the space of subgroups, an auxiliary representation on a field of quotient groups, and an induction on the minimax rank. We also derive a density version for subsets of such rings. In the other direction, we show that Khintchine recurrence can fail when the derived group is free abelian of infinite rank or an infinite elementary abelian $p$-group. Finally, building on recent work of Chapman and of Farhangi and Rodr\'iguez Mart\'in, we prove partition regularity for the sets of indices that are good for nice recurrence along all VIP-systems with minimax derived group simultaneously.
\end{abstract}

\maketitle

\section{Introduction}

\subsection{Khintchine's theorem and its polynomial extensions}
The point of departure for this paper is the following classical refinement of the Poincar\'e recurrence theorem.

\begin{theorem}[Khintchine \cite{Kh34}]\label{thm:Kh}
For any invertible probability measure preserving system $(X,\cB,\mu,T)$, any $A\in\cB$ and any $\eps>0$, the set
\[
\{n\in\Z:\mu(A\cap T^{-n}A)>\mu(A)^2-\eps\}
\]
is syndetic, i.e.\ has bounded gaps.
\end{theorem}

Theorem~\ref{thm:Kh} is an immediate consequence of von Neumann's ergodic theorem. If $P$ denotes the orthogonal projection of $L^2(\mu)$ onto the space of $T$-invariant functions, then the averages of $\mu(A\cap T^{-n}A)$ over any sequence of intervals of increasing length converge to $\ip{P1_A}{1_A}=\norm{P1_A}^2\ge\mu(A)^2$. Note that the only property of $P$ which matters here is that it is an \emph{orthogonal projection} which fixes the constants. This simple observation will accompany us throughout the paper.

One can ask whether the set of return times in Theorem~\ref{thm:Kh} has a finer structure, and whether $n$ can be replaced by $q(n)$, where $q$ is a polynomial. Both questions were answered by Bergelson, Furstenberg and McCutcheon. Recall that a subset of an abelian group is called an \emph{IP$^*$ set} if it has non-trivial intersection with the set of finite sums $\{\sum_{i\in\alpha}r_i:\alpha\subset\N\text{ finite, non-empty}\}$ of any sequence $(r_i)_{i\in\N}$ in the group. Every IP$^*$ set is syndetic, but not vice versa: the odd integers form a syndetic set which is not IP$^*$. Moreover, it follows from Hindman's theorem \cite{Hi74} that, unlike syndetic sets, IP$^*$ sets have the finite intersection property.

\begin{theorem}[\cite{BFM96}]\label{thm:BFM}
Let $q\in\Z[x]$ with $q(0)=0$. For any invertible probability measure preserving system $(X,\cB,\mu,T)$, any $A\in\cB$ and any $\eps>0$, the set $\{n\in\Z:\mu(A\cap T^{-q(n)}A)>\mu(A)^2-\eps\}$ is IP$^*$.
\end{theorem}

The goal of this paper is to find out to what extent Theorem~\ref{thm:BFM} is a phenomenon about \emph{finitely generated} groups. To motivate the discussion, consider the following question.

\smallskip
\emph{Let $(T_t)_{t\in\Zp}$ be a measure preserving action of the group $\Zp$ and let $q\in\Zp[x]$ with $q(0)=0$. Is the set $\{t\in\Zp:\mu(A\cap T_{q(t)}^{-1}A)>\mu(A)^2-\eps\}$ always IP$^*$?}

\smallskip
The proof of Theorem~\ref{thm:BFM} does not apply here. As was pointed out by Bergelson and Robertson \cite[discussion following Theorem~1.17]{BR16}, the IP-polynomial method runs into complications when the additive group of the underlying ring is not finitely generated. We will see that the answer to the above question is nevertheless positive, and that $\Zp$ can be replaced by any commutative ring whose additive group satisfies a mild finiteness condition. We will also see that \emph{some} condition of this kind is unavoidable.

\subsection{VIP-systems}
The natural framework for our discussion is that of VIP-systems. Let $\cF$ denote the family of finite non-empty subsets of $\N$, and let $G$ be an abelian group. For $\alpha,\beta\in\cF$ we write $\alpha<\beta$ if $\max\alpha<\min\beta$. A map $n\colon\cF\to G$ of the form $n(\alpha)=\sum_{i\in\alpha}r_i$ is called an \emph{IP-system}; IP-systems are characterized by the identity $n(\alpha\cup\beta)=n(\alpha)+n(\beta)$ for disjoint $\alpha,\beta$ and may be viewed as ``generalized homomorphisms''. \emph{VIP-systems} are, correspondingly, ``generalized polynomials'': these are the maps $v\colon\cF\to G$ which are annihilated by taking sufficiently many discrete derivatives
\[
(D_\alpha v)(\beta)=v(\alpha\cup\beta)-v(\alpha)-v(\beta)\qquad(\alpha<\beta);
\]
see \cite{BFM96,BM00,McC99} and Definition~\ref{def:VIP} below. If $n$ is an IP-system in a commutative ring and $q$ is a polynomial with $q(0)=0$, then $v(\alpha)=q(n(\alpha))$ is a VIP-system. For instance, for $q(x)=x^2$ one has $(D_\alpha v)(\beta)=2n(\alpha)n(\beta)$, which is an IP-system in $\beta$.

The \emph{derived group} $W(v)$ of a VIP-system $v$ is the group generated by $v$ and all its iterated derivatives, where maps which agree on all $\beta$ with $\min\beta$ large are identified. We call $v$ an \emph{FVIP-system} if $W(v)$ is finitely generated. Let us also recall that an \emph{IP-ring} is a family of the form $\cF^{(1)}=\{\bigcup_{i\in\beta}\gamma_i:\beta\in\cF\}$, where $\gamma_1<\gamma_2<\cdots$ in $\cF$, and that $\IPlim_{\alpha\in\cF^{(1)}}y_\alpha=y$ means that $y_\alpha$ is arbitrarily close to $y$ for all $\alpha\in\cF^{(1)}$ with $\min\alpha$ sufficiently large. The following result plays, for FVIP-systems, the role which von Neumann's theorem plays for a single unitary operator.

\begin{theorem}[{\cite[Theorem~1.8]{BFM96}, \cite[Theorem~1.9]{BHKM06}}]\label{thm:FVIP}
Let $v$ be an FVIP-system in an abelian group of unitary operators on a Hilbert space $\cH$. If $\cF^{(1)}$ is an IP-ring along which the weak limit $P=IP-\lim_{\alpha\in\cF^{(1)}}v(\alpha)$ exists, then $P$ is an orthogonal projection.
\end{theorem}

See also \cite{McC05} for applications to multiple recurrence and \cite{ZK12, ZK13} for nilpotent groups. By the observation made after Theorem~\ref{thm:Kh}, Theorem~\ref{thm:FVIP} implies a version of Khintchine's theorem along any FVIP-system and, in particular, Theorem~\ref{thm:BFM}. Now, natural VIP-systems which are not FVIP occur already in \cite{BHKM06}, and it is easy to come up with polynomial examples. Indeed, if $n(\alpha)=\sum_{i\in\alpha}p^{-i}\in\Zp$ and $v(\alpha)=n(\alpha)^2$, then the derivatives $2n(\alpha)\,n(\cdot)$ involve arbitrarily large denominators. One is thus led to ask which algebraic properties of $W(v)$ are responsible for the validity of Theorem~\ref{thm:FVIP}.

The assumption on $W(v)$ cannot simply be dropped. A counterexample in \cite{BFM96} shows that the weak limit need not be a projection for a general VIP-system, and Zelada \cite{Ze26} has recently constructed polynomial maps $\F_2^\omega\to\F_2^\omega$ along which Khintchine recurrence itself fails, thereby disproving a conjecture of Bergelson and McCutcheon.

\subsection{Main results}
An abelian group is called \emph{minimax} if it has a finite series each of whose factors is either cyclic or quasicyclic, i.e.\ isomorphic to a Pr\"ufer group $\Zpi$. The class of minimax groups contains all finitely generated abelian groups, the groups $\Zp$ and $\Zpi$, their finite direct sums, and all abelian groups with only countably many subgroups (see Section~\ref{sec:minimax}). On the other hand, neither $\Q$ nor an infinite direct sum of non-trivial groups is minimax. Our main result reads as follows.

\begin{mainthm}\label{thm:A}
Let $G$ be an abelian group acting by unitary operators $(U_g)_{g\in G}$ on a separable Hilbert space $\cH$, and let $v$ be a $G$-valued VIP-system whose derived group $W(v)$ is minimax. Then every IP-ring $\cF^{(1)}$ contains a sub-IP-ring $\cF^{(2)}$ such that, for every $w\in W(v)$, the limit
\[
P_w=WOT-\lim_{\alpha\in\cF^{(2)}}U_{w(\alpha)}
\]
exists and is an orthogonal projection. In particular, $P_v$ is an orthogonal projection.
\end{mainthm}

As in the classical situation, one immediately obtains a Khintchine-type theorem.

\begin{maincor}\label{cor:B}
Let $G$ be an abelian group of invertible measure-preserving transformations $(T_g)_{g\in G}$ of a probability space $(X,\cB,\mu)$, and let $v$ be a $G$-valued VIP-system whose derived group is minimax. Then for every $A\in\cB$ and every $\eps>0$ the set
\[
\{\alpha\in\cF:\mu(A\cap T_{v(\alpha)}^{-1}A)>\mu(A)^2-\eps\}
\]
is an IP$^*$ set in $\cF$, i.e.\ it meets every IP-ring. If $L^2(\mu)$ is separable, then every IP-ring contains a sub-IP-ring $\cF^{(2)}$ such that $IP-\lim_{\alpha\in\cF^{(2)}}\mu(A\cap T_{v(\alpha)}^{-1}A)\ge\mu(A)^2$ for all $A\in\cB$ simultaneously.
\end{maincor}

\begin{remark}\label{rem:mean}
It is instructive to compare Theorem~\ref{thm:A} with the mean ergodic theorem. Since $P_v$ is an orthogonal projection, $\norm{U_{v(\alpha)}f-f}^2\to2(\norm f^2-\norm{P_vf}^2)$ along $\cF^{(2)}$, so the range of $P_v$ consists of the vectors which are \emph{rigid}, rather than invariant, along $v$. For example, if $T$ is an irrational rotation and $v(\alpha)=T^{n(\alpha)}$ for an IP-system $n$ in $\Z$, then $P_v=I$. In one respect IP-limits behave better than Ces\`aro limits, since the latter need not be projections when taken along polynomials: if $U$ is multiplication by $\omega=e^{2\pi i/3}$ on $\C$, then $\frac1N\sum_{n\le N}U^{n^2}\to\frac{1+2\omega}3=\frac i{\sqrt3}$.
\end{remark}

We now return to polynomials. The first part of the following theorem contains the answer to the question posed above. The second part shows that this answer cannot be derived from Theorem~\ref{thm:FVIP}, even if one is willing to pass to a sub-IP-ring.

\begin{mainthm}\label{thm:C}
\begin{enumerate}[label=\textup{(\roman*)}]
\item Let $R$ be a commutative ring whose additive group is minimax, let $q\in R[x_1,\dots,x_k]$ with $q(0)=0$, and let $(T_r)_{r\in R}$ be a measure preserving action of $(R,+)$ on a probability space $(X,\cB,\mu)$. Then for every $A\in\cB$ and every $\eps>0$ the set
\[
\{r\in R^k:\mu(A\cap T_{q(r)}^{-1}A)>\mu(A)^2-\eps\}
\]
is IP$^*$ in $R^k$.
\item Let $p$ be a prime, let $q\in\Zp[x]$ with $q(0)=0$ and $\deg q\ge2$, let $n(\alpha)=\sum_{i\in\alpha}p^{-i}$, and let $\rho$ be the identity of $\Zp$ or the quotient map $\Zp\to\Zp/\Z\cong\Zpi$. Then $\rho\circ q\circ n$ is a VIP-system whose restriction to any IP-ring is not an FVIP-system.
\end{enumerate}
\end{mainthm}

Theorem~\ref{thm:C}(i) applies, for example, to the rings $\Z[1/m]$ and, more generally, to $\mathcal O_K[1/m]$, where $\mathcal O_K$ is the ring of integers of a number field $K$. Indeed, $\mathcal O_K[1/m]$ is additively isomorphic to $\Z[1/m]^r$, where $r=[K:\Q]$. As for the actions, one can take the restriction to $\Zp\subset\R$ of an arbitrary measure-preserving flow.

\subsection{A combinatorial application}
Via Furstenberg's correspondence principle, Theorem~\ref{thm:C} has implications for sets of positive density. Given a countable abelian group $G$ and a set $E\subseteq G$, the \emph{upper Banach density} of $E$ is
\[
d^*(E)=\sup_{(F_N)}\limsup_{N\to\infty}\frac{\abs{E\cap F_N}}{\abs{F_N}},
\]
where the supremum is taken over all F\o lner sequences $(F_N)$ in $G$.

\begin{maincor}\label{cor:density}
Let $R$ be a commutative ring whose additive group is minimax, and let $q\in R[x_1,\dots,x_k]$ with $q(0)=0$. Then for every $E\subseteq R$ and every $\eps>0$ the set
\[
\{r\in R^k:d^*\bigl(E\cap(E-q(r))\bigr)>d^*(E)^2-\eps\}
\]
is IP$^*$ in $R^k$.
\end{maincor}

Here is a concrete special case. \emph{Let $q\in\Zp[x]$ be a non-zero polynomial with $q(0)=0$, and let $E\subseteq\Zp$ satisfy $d^*(E)>0$. Then there are $x\in\Zp$ and a finite non-empty set $\alpha\subset\N$ such that
\[
x\in E,\qquad x+q\Bigl(\sum_{i\in\alpha}p^{-i}\Bigr)\in E,\qquad q\Bigl(\sum_{i\in\alpha}p^{-i}\Bigr)\ne0,
\]
and $\min\alpha$ can be chosen arbitrarily large.} See Section~\ref{sec:density}. Polynomial Szemer\'edi theorems over countable integral domains were obtained by Bergelson, Leibman and McCutcheon in \cite{BLM05}; in particular, the mere existence of configurations $\{x,x+q(u)\}\subseteq E$ with $u\ne0$ is known in great generality. The new features of Corollary~\ref{cor:density} are the optimal lower bound $d^*(E)^2-\eps$ and the fact that the set of ``return times'' is IP$^*$, so that $u$ can be chosen from any prescribed set of finite sums.

\subsection{How sharp is Theorem~\ref{thm:A}?}
In Section~\ref{sec:sharp} we give, for every prime $p$, a short explicit example of a VIP-system $v$ and a set $A$ such that
\[
\mu(A)=\frac1p\qquad\text{and}\qquad\mu(A\cap T_{v(\alpha)}^{-1}A)=\frac1{p^3}\quad\text{for \emph{all} }\alpha\in\cF .
\]
In these examples $W(v)$ is an infinite elementary abelian $p$-group; for $p=2$ one can also arrange that $W(v)$ is a free abelian group of infinite rank (Proposition~\ref{prop:sharp}). For $p=2$ and elementary abelian groups this phenomenon was discovered by Zelada \cite{Ze26}.

Now let $\Gamma$ be an abelian group, and let us say, for the purposes of this discussion, that $\Gamma$ is \emph{good} if the first assertion of Corollary~\ref{cor:B} holds for all VIP-systems $v$ with $W(v)$ embeddable in $\Gamma$. By Corollary~\ref{cor:B}, minimax groups are good, and by the above examples a good group has finite torsion-free rank and finite $p$-rank for every $p$. The groups $\Q$, $\Q/\Z$ and $\bigoplus_p\Z/p\Z$ satisfy the second condition but not the first, and we do not know whether they are good (see Question~\ref{q:rank}).

\subsection{Partition regularity}
A set $R\subseteq\N$ is called a \emph{set of nice recurrence} if for any invertible probability measure preserving system $(X,\cB,\mu,T)$, any $A\in\cB$ and any $\eps>0$ there is $n\in R$ with $\mu(A\cap T^{-n}A)>\mu(A)^2-\eps$. Chapman \cite{Ch26} and, independently, Farhangi and Rodr\'iguez Mart\'in \cite{FR26} have recently proved that sets of nice recurrence are partition regular, thereby answering a question of Bergelson. In our setup, it is natural to ask for recurrence along a whole class of VIP-systems simultaneously. The difficulty is that the ``good'' cell of a partition may, a priori, depend on the system.

Given a VIP-system $v$ into $G$, we call $R\subseteq\cF$ \emph{nice for $v$} if for every measure preserving $G$-action $(T_g)$ on a probability space $(X,\cB,\mu)$, every $A\in\cB$ and every $\eps>0$ there is $\alpha\in R$ with $\mu(A\cap T_{v(\alpha)}^{-1}A)>\mu(A)^2-\eps$. For a class $\cC$ of VIP-systems, we call $R$ \emph{$\cC$-nice} if it is nice for every $v\in\cC$.

\begin{mainthm}\label{thm:D}
Let $\cC$ be the class of all FVIP-systems into abelian groups or the class of all VIP-systems into abelian groups with a minimax derived group. If $R\subseteq\cF$ is $\cC$-nice and $R=R_1\cup\dots\cup R_r$, then some $R_i$ is $\cC$-nice.
\end{mainthm}

By Corollary~\ref{cor:B}, every IP-ring is $\cC$-nice for these classes. In contrast, the examples mentioned above show that for the class of \emph{all} VIP-systems, not even $\cF$ itself is $\cC$-nice.

\subsection{Some words about the proof of Theorem~\ref{thm:A}}
As in \cite{BFM96, BHKM06, ZK12}, we argue by induction on the degree of $v$. By the induction hypothesis, the limits $P_w$, where $w$ runs over the group $\Wl(v)$ generated by the proper derivatives of $v$, are commuting projections. When $\Wl(v)$ is finitely generated, one can use the ascending chain condition to split $\cH$ according to the subgroups of $\Wl(v)$. In our situation this condition is no longer available, as the chain $\Z\subset p^{-1}\Z\subset p^{-2}\Z\subset\cdots$ in $\Zp$ shows. Our substitute for it is a projection-valued measure on the compact space of \emph{all} subgroups of $\Wl(v)$ (Lemma~\ref{lem:decomp}).

On the atoms of this measure which correspond to subgroups of finite index, a direct estimate shows that $P_v$ is idempotent. On the rest of the space, where the measure may well be non-atomic, we show that $P_v=0$. By a version of van der Corput's lemma, this amounts to showing that, for a measure $\sigma$ on subgroups $S$ of infinite index, $\sigma\{S:[D_\alpha v]\in S\}\to0$ along some IP-ring (Proposition~\ref{prop:key}). The key observation is that these numbers are matrix coefficients of a unitary representation on the field of Hilbert spaces $\ell^2(W_0/S)$, to which the induction hypothesis can be applied once more, since $\alpha\mapsto[D_\alpha v]$ has smaller degree than $v$. If they did not tend to $0$, one could construct an IP-ring along which $[D_\alpha v]$ stays in a subgroup of infinite index, and this is ruled out by an appropriate choice of the initial IP-ring. It is here that the minimax condition is crucial: the \emph{minimax rank}, unlike the torsion-free rank, strictly drops when one passes to a subgroup of infinite index.

\subsection{Structure of the paper}
In Section~\ref{sec:prelim} we collect the necessary facts about IP-limits, VIP-systems and minimax groups. Section~\ref{sec:hilbert} contains auxiliary results, including the lemma on spectral measures. Theorem~\ref{thm:A} is proved in Section~\ref{sec:proofA}. In Section~\ref{sec:khin} we derive Corollaries~\ref{cor:B} and~\ref{cor:density} and Theorem~\ref{thm:C}, and discuss examples in which recurrence fails. Section~\ref{sec:PR} is devoted to partition regularity. Finally, in Section~\ref{sec:open} we formulate some open questions.\\

\noindent\textbf{AI disclosure:} We used ChatGPT-6.2 to check the proofs of
primitive versions of of the work. During these interactions, ChatGPT provided
useful conceptual simplifications and pointed us to relevant results in the literature. The ideas and
concepts that AI brought to our attention during this process motivated our independent formulation.  The authors also used ChatGPT to rewrite several parts more clearly and to check the final
paper for grammatical and mathematical correctness. The authors take full responsibility for the
correctness of all statements and proofs in this paper.

\section{Preliminaries}\label{sec:prelim}

\subsection{IP-rings and IP-limits}
We first fix some notation and make the definitions from the introduction precise. For $N\ge0$ let $\cF_{>N}=\{\alpha\in\cF:\min\alpha>N\}$, and put $\cF_{>\alpha}=\cF_{>\max\alpha}$; the sets $\cF_{>N}$ are called \emph{tails}. If $\gamma_1<\gamma_2<\cdots$ in $\cF$, the set $\FU(\gamma_i)_{i\ge1}=\{\bigcup_{i\in\beta}\gamma_i:\beta\in\cF\}$ is an \emph{IP-ring}; for finite sequences $\FU(\gamma_1,\dots,\gamma_n)$ is defined analogously. A \emph{sub-IP-ring} of $\cF^{(1)}$ is an IP-ring contained in $\cF^{(1)}$. If $\delta_1<\delta_2<\cdots$ lie in $\cF^{(1)}$, then $\FU(\delta_j)_{j\ge1}\subseteq\cF^{(1)}$.

Let $Y$ be a topological space, and let $y_\alpha\in Y$ be defined for $\alpha$ in $\cF^{(1)}\cap\cF_{>N}$. We write $\IPlim_{\alpha\in\cF^{(1)}}y_\alpha=y$ if for every neighbourhood $V$ of $y$ there is $M$ with $y_\alpha\in V$ for all $\alpha\in\cF^{(1)}\cap\cF_{>M}$. IP-limits persist along sub-IP-rings. We use the following two facts. If an IP-ring is coloured with finitely many colours, it contains a monochromatic sub-IP-ring (Hindman's theorem \cite{Hi74}; see also \cite{Ba74}). If $Y$ is compact and metrizable, then every family in $Y$ indexed by an IP-ring has an IP-limit along some sub-IP-ring \cite{FK85}, \cite[Chapter~8]{Fu81}; applying this to countable products, one obtains simultaneous convergence of countably many families.

\subsection{VIP-systems and derived groups}
Let $G$ be an abelian group, written multiplicatively, with identity $e$. A \emph{partial map} is a map $u\colon\cF_{>N}\to G$ for some $N\ge0$. Its \emph{germ} $[u]$ is its class modulo agreement on a common tail; germs form an abelian group $\cG(G)$. For $\alpha\in\cF_{>N}$ the derivative $D_\alpha u\colon\cF_{>\alpha}\to G$ is
\[
(D_\alpha u)(\beta)=u(\alpha\cup\beta)\,u(\alpha)^{-1}u(\beta)^{-1}.
\]

\begin{definition}\label{def:VIP}
A partial map $u\colon\cF_{>N}\to G$ is a \emph{VIP-system of degree at most $d$}, $d\ge1$, if $(D_{\alpha_d}\cdots D_{\alpha_1}u)(\beta)=e$ whenever $\alpha_1<\dots<\alpha_d<\beta$ in $\cF_{>N}$. Let $\Wl(u)\le\cG(G)$ be the group generated by the germs of all derivatives $D_{\alpha_r}\cdots D_{\alpha_1}u$ with $r\ge1$ and $\alpha_1<\dots<\alpha_r$ in $\cF_{>N}$, and let $W(u)=\langle[u],\Wl(u)\rangle$ be the \emph{derived group} of $u$. We call $u$ an \emph{FVIP-system} if $W(u)$ is finitely generated.
\end{definition}

Both groups are countable. In \cite{BHKM06} the derived group is generated by the derivatives of positive order, and FVIP-systems, defined there by an explicit formula, have finitely generated derived groups. Since $W(u)/\Wl(u)$ is cyclic, $W(u)$ is finitely generated (or minimax) if and only if $\Wl(u)$ is. IP-limits involving a germ are computed with any representative.

\begin{lemma}\label{lem:deriv}
Let $u,u'\colon\cF_{>N}\to G$ be partial maps.
\begin{enumerate}[label=\textup{(\alph*)}]
\item $D_\alpha(uu')=D_\alpha u\,D_\alpha u'$; and if $u=u'$ on $\cF_{>M}$, then $D_\alpha u=D_\alpha u'$ for $\alpha\in\cF_{>M}$.
\item If $\alpha<\gamma$ in $\cF_{>N}$, then $D_{\alpha\cup\gamma}u=(D_\alpha u)(D_\gamma u)(D_\gamma D_\alpha u)$ on $\cF_{>\gamma}$.
\item Put $\varphi_u(\alpha)=[D_\alpha u]$. Then $D_\alpha\varphi_u=\varphi_{D_\alpha u}$ on $\cF_{>\alpha}$.
\end{enumerate}
\end{lemma}

\begin{proof}
(a) is clear. For $\alpha<\gamma<\beta$,
\[
(D_\gamma D_\alpha u)(\beta)\,(D_\alpha u)(\beta)=\frac{(D_\alpha u)(\gamma\cup\beta)}{(D_\alpha u)(\gamma)}=\frac{u(\alpha\cup\gamma\cup\beta)\,u(\gamma)}{u(\gamma\cup\beta)\,u(\alpha\cup\gamma)},
\]
and multiplication by $(D_\gamma u)(\beta)$ gives (b). Taking germs in (b) gives $(D_\alpha\varphi_u)(\gamma)=[D_\gamma D_\alpha u]=\varphi_{D_\alpha u}(\gamma)$.
\end{proof}

\begin{lemma}\label{lem:derived}
Let $u\colon\cF_{>N}\to G$ be a VIP-system of degree at most $d$.
\begin{enumerate}[label=\textup{(\alph*)}]
\item Every $w\in W(u)$ has a representative $\widetilde w$ which is a VIP-system of degree at most $d$ with $W(\widetilde w)\le W(u)$. If $d\ge2$ and $w\in\Wl(u)$, then $\widetilde w$ can be chosen of degree at most $d-1$ with $W(\widetilde w)\le\Wl(u)$.
\item If $d\ge2$, then $\varphi_u\colon\cF_{>N}\to\Wl(u)$, $\varphi_u(\alpha)=[D_\alpha u]$, is a VIP-system of degree at most $d-1$, and $W(\varphi_u)$ is isomorphic to a quotient of $W(u)$.
\item Let $\eta_1<\eta_2<\cdots$ in $\cF_{>N}$ and $\theta(\beta)=\bigcup_{i\in\beta}\eta_i$. Then $u\circ\theta$ is a VIP-system of degree at most $d$, and $W(u\circ\theta)$ is isomorphic to a subgroup of a quotient of $W(u)$.
\end{enumerate}
\end{lemma}

\begin{proof}
(a) Write $w$ as a finite product of integer powers of germs of derivatives $u_j$ of $u$ of orders $r_j\ge0$ (with $u_j=u$ if $r_j=0$), and let $\widetilde w$ be the corresponding product of maps on a tail $\cF_{>M}$, where $M$ is at least the maximum of all index sets occurring in the $u_j$. By Lemma~\ref{lem:deriv}(a), a derivative of $\widetilde w$ of order $s$ is the product of the corresponding powers of derivatives of $u$ of orders $r_j+s$. This gives the first assertion, and the second follows since all $r_j\ge1$ if $w\in\Wl(u)$.

(b) By Lemma~\ref{lem:deriv}(c), $(D_{\alpha_{d-1}}\cdots D_{\alpha_1}\varphi_u)(\gamma)=[D_\gamma D_{\alpha_{d-1}}\cdots D_{\alpha_1}u]=[e]$. By Lemma~\ref{lem:deriv}(a) the map $[w]\mapsto[\varphi_w]$ is a well-defined homomorphism on germs, and by Lemma~\ref{lem:deriv}(c) it carries the generators of $W(u)$ to those of $W(\varphi_u)$.

(c) We have $D_\gamma(u\circ\theta)=(D_{\theta(\gamma)}u)\circ\theta$, and $[h]\mapsto[h\circ\theta]$ is a homomorphism on germs because $\min\eta_i\to\infty$.
\end{proof}

By (c) we may re-index an IP-ring $\FU(\eta_i)_{i\ge1}$ by $\cF$ whenever convenient; this preserves $<$, unions, degrees and, by Lemma~\ref{lem:rank}(i) below, minimaxity of derived groups.

\subsection{Minimax groups}\label{sec:minimax}
In this subsection, groups are written additively. For a minimax abelian group $A$, let the \emph{minimax rank} $m(A)$ be the number of infinite factors in a finite series with cyclic or quasicyclic factors. We need the following standard facts; cf.\ \cite{LR04}.

\begin{lemma}\label{lem:rank}
Let $A$ be a minimax abelian group.
\begin{enumerate}[label=\textup{(\roman*)}]
\item Subgroups, quotients and abelian extensions of minimax groups are minimax.
\item $m(A)$ is well defined, and $m(A)=m(B)+m(A/B)$ for $B\le A$.
\item $m(B)\le m(A)$ for $B\le A$, with equality if and only if $[A:B]<\infty$.
\item $A$ is countable and has only countably many subgroups of finite index.
\end{enumerate}
\end{lemma}

\begin{proof}
(i) Intersect a series of $A$ with $B$, project it to $A/B$, and concatenate series for extensions; subgroups and quotients of cyclic or quasicyclic groups are again of this kind. (ii) In a finite chain in $\Z$ or $\Zpi$ exactly one factor is infinite, because non-zero subgroups of $\Z$ have finite index and proper subgroups of $\Zpi$ are finite. Hence $m(A)$ is unchanged by refinement, and it is well defined by the Schreier refinement theorem \cite{Ro96}. Concatenation gives additivity. (iii) follows, as $m(A/B)=0$ if and only if $A/B$ is finite. (iv) Countability is clear. The minimax group $A/nA$ has exponent dividing $n$, so all factors in its series are finite and $A/nA$ is finite. A subgroup of index $n$ contains $nA$, so there are finitely many of them for each $n$.
\end{proof}

Finitely generated groups are minimax, and so are $\Zpi$, $\Zp$ (use $0\le\Z\le\Zp$), and finite direct sums of such groups. A further class of examples is the following. We say that an abelian group has \CS{} if it has at most countably many subgroups; this property passes to subgroups and quotients.

\begin{proposition}\label{prop:CS}
Every abelian group with \CS{} is minimax. The converse fails: $\Zpi^2$ and $\Zp^2$ do not have \CS.
\end{proposition}

\begin{proof}
Let $A$ have \CS. Then no subgroup of a quotient of $A$ is an infinite direct sum of non-zero groups, since distinct sets of summands generate distinct subgroups. Let $T$ be the torsion subgroup of $A$. A maximal independent family in $A/T$ is finite and generates a free subgroup $L$ with torsion quotient. By Lemma~\ref{lem:rank}(i), it therefore suffices to treat torsion groups with \CS, and, as these have only finitely many non-zero primary components, $p$-groups $P$ with \CS. Then $P[p]=\{x:px=0\}$ is finite, and we induct on $\dim_{\F_p}P[p]$ over all $p$-groups with finite $P[p]$. All groups $P[p^k]$ are finite. If $P$ has bounded exponent, it is finite. Otherwise K\"onig's lemma yields $x_k\in P$ of order $p^k$ with $px_{k+1}=x_k$ for all $k\ge1$, and $C=\bigcup_k\langle x_k\rangle\cong\Zpi$. If $py\in C$, then $py=pc$ for some $c\in C$, so $P[p]\to(P/C)[p]$ is onto with kernel $C[p]\ne0$. By induction $P/C$ is minimax, and hence so is $P$.

For the converse, every $p$-adic integer $a$ acts as an endomorphism on $\Zpi$, and distinct $a$ act differently. The graphs $\{(x,ax)\}$ are therefore uncountably many distinct subgroups of $\Zpi^2$, which is a quotient of $\Zp^2$.
\end{proof}

\section{Hilbert space and combinatorial lemmas}\label{sec:hilbert}

In this section we assemble the tools needed for the proof of Theorem~\ref{thm:A}. The first three lemmas are well known in one form or another; the main novelty is Lemma~\ref{lem:decomp}.

\begin{lemma}\label{lem:proj}
If $P$ is a bounded operator on a Hilbert space with $P^2=P$ and $\norm P\le1$, then $P$ is an orthogonal projection.
\end{lemma}

\begin{proof}
Let $x\in\Ran P$ and $y\in\ker P$. For $t\in\C$ we have $P(x+ty)=x$, hence $\norm x^2\le\norm{x+ty}^2$. Taking $t=-s\ip xy$ with small $s>0$ gives $\ip xy=0$. Thus $\Ran P\perp\ker P$.
\end{proof}

\begin{lemma}\label{lem:finite}
Let $K$ be a finite abelian group, $\cF^{(1)}$ an IP-ring and $\psi\colon\cF_{>N}\to K$ a VIP-system of degree at most $k$. Then there is a sub-IP-ring $\cF^{(2)}\subseteq\cF^{(1)}\cap\cF_{>N}$ on which $\psi$ is trivial.
\end{lemma}

\begin{proof}
We may assume $\cF^{(1)}\subseteq\cF_{>N}$. We write $K$ additively and induct on $k$. If $k=1$, Hindman's theorem gives a sub-IP-ring on which $\psi$ is constant, say $\psi\equiv c$; for $\alpha<\beta$ in it, $c=\psi(\alpha\cup\beta)=2c$, so $c=0$.

Let $k\ge2$. We choose inductively $\gamma_1<\gamma_2<\cdots$ and sub-IP-rings $\cF^{(1)}=\cR_0\supseteq\cR_1\supseteq\cdots$ with $\gamma_n\in\cR_{n-1}$, such that all elements of $\cR_n$ are $>\gamma_n$ and $(D_\alpha\psi)(\beta)=0$ for all $\alpha\in\FU(\gamma_1,\dots,\gamma_n)$ and $\beta\in\cR_n$; this is possible by the induction hypothesis, applied successively to the finitely many systems $D_\alpha\psi$ of degree at most $k-1$. If $\alpha<\beta$ in $\FU(\gamma_i)_{i\ge1}$ and $n$ is the largest index with $\gamma_n\subseteq\alpha$, then $\beta\in\cR_n$, so $(D_\alpha\psi)(\beta)=0$. Thus $\psi$ is additive on $\FU(\gamma_i)_{i\ge1}$, and the case $k=1$ applies.
\end{proof}

\begin{lemma}[IP van der Corput lemma; cf.\ \cite{FK85,BFM96}]\label{lem:vdC}
Let $(x_\gamma)_{\gamma\in\cF^{(1)}}$ be a bounded family in a Hilbert space, indexed by an IP-ring, with $\wlim_{\gamma\in\cF^{(1)}}x_\gamma=y$. Suppose that the limits
\[
c(\alpha)=IP-\lim_{\beta\in\cF^{(1)},\,\beta>\alpha}\ip{x_{\alpha\cup\beta}}{x_\beta}
\]
exist and that $\IPlim_{\alpha\in\cF^{(1)}}c(\alpha)=0$. Then $y=0$.
\end{lemma}

\begin{proof}
Let $\norm{x_\gamma}\le M$, $\eps>0$ and $L\in\N$. Choose $m_0$ such that $\re\ip{x_\gamma}y\ge\norm y^2-\eps$ and $\abs{c(\gamma)}<\eps$ if $\gamma\in\cF^{(1)}\cap\cF_{>m_0}$. Choose $\alpha_1<\dots<\alpha_L$ in $\cF^{(1)}\cap\cF_{>m_0}$ inductively, with $\min\alpha_k$ so large that $\abs{\ip{x_{\sigma\cup\beta}}{x_\beta}}<\eps$ for all $\sigma\in\FU(\alpha_1,\dots,\alpha_{k-1})$ and all $\beta\in\cF^{(1)}$ with $\min\beta\ge\min\alpha_k$. Put $\beta_k=\alpha_k\cup\dots\cup\alpha_L$. For $i<j$ we have $\beta_i=\sigma\cup\beta_j$ with $\sigma=\alpha_i\cup\dots\cup\alpha_{j-1}$, so $\abs{\ip{x_{\beta_i}}{x_{\beta_j}}}<\eps$. Hence
\[
\norm y^2-\eps\le\re\Bigl\langle\frac1L\sum_{k=1}^Lx_{\beta_k},y\Bigr\rangle\le\Bigl(\frac{M^2}L+\eps\Bigr)^{1/2}\norm y .
\]
Let $L\to\infty$ and then $\eps\to0$.
\end{proof}

For a countable abelian group $W_0$ let $\Sub(W_0)\subseteq\{0,1\}^{W_0}$ be the compact metrizable space of its subgroups. As was explained in the introduction, the following lemma is our substitute for the ascending chain condition.

\begin{lemma}[Spectral measure on subgroups]\label{lem:decomp}
Let $W_0$ be a countable abelian group and $\{P_w:w\in W_0\}$ a commuting family of orthogonal projections on a Hilbert space $\cH$ such that $\{w\in W_0:P_wf=f\}$ is a subgroup of $W_0$ for every $f\in\cH$. Then there is a projection-valued Borel measure $E$ on $\Sub(W_0)$ with
\[
E\{S:w\in S\}=P_w\qquad(w\in W_0).
\]
For $S\le W_0$, $E(\{S\})$ is the orthogonal projection onto
\[
\cE_S=\bigcap_{w\in S}\Ran P_w\cap\bigcap_{w\in W_0\setminus S}\ker P_w .
\]
In particular, the spaces $\cE_S$ are pairwise orthogonal, and for $f\in\cH$ the finite measure $\sigma_f=\ip{E(\cdot)f}f$ satisfies $\sigma_f\{S:w\in S\}=\norm{P_wf}^2$ and $\sigma_f(\{S\})=\norm{E(\{S\})f}^2$.
\end{lemma}

\begin{proof}
By the spectral theorem for the commuting projections $P_w$ there is a projection-valued Borel measure $E$ on $Y=\{0,1\}^{W_0}$ with $E\{x:x_w=1\}=P_w$. The complement of $\Sub(W_0)$ in $Y$ is the union of $\{x_e=0\}$ and the countably many sets $\{x_v=x_w=1,\ x_{vw^{-1}}=0\}$. Their $E$-measures are $I-P_e=0$ and $P_vP_w(I-P_{vw^{-1}})=0$; the latter holds because $\Ran(P_vP_w)=\Ran P_v\cap\Ran P_w\subseteq\Ran P_{vw^{-1}}$ by hypothesis. So $E$ is concentrated on $\Sub(W_0)$. Since $\{S\}$ is the intersection of the sets $\{x_w=1\}$, $w\in S$, and $\{x_w=0\}$, $w\notin S$, the projection $E(\{S\})$ is the strong limit of the finite products of the corresponding commuting projections, that is, the projection onto $\cE_S$.
\end{proof}

\section{Proof of Theorem~\ref{thm:A}}\label{sec:proofA}

We prove the following statement by induction on $d\ge1$.

\smallskip
\noindent$(A_d)$ \emph{For all $G$, $(U_g)$ and $\cH$ as in Theorem~\ref{thm:A}, and all VIP-systems $v$ of degree at most $d$, defined on a tail, with $W(v)$ minimax, the conclusion of Theorem~\ref{thm:A} holds.}

\subsection{Existence of the limits, and the case \texorpdfstring{$d=1$}{d=1}}
The closed unit ball of $B(\cH)$ is compact and metrizable in the weak operator topology, and $W(v)$ is countable.
Since $\cH$ is separable, the closed unit ball $B_1$ of $B(\cH)$ is compact
and metrizable in the weak operator topology. As $W(v)$ is countable, the
product $\prod_{w\in W(v)}B_1$ is also compact and metrizable. Applying the
convergence result quoted in Section~\ref{sec:prelim} to the family
$\alpha\mapsto(U_{w(\alpha)})_{w\in W(v)}$, we obtain a single sub-IP-ring
$\cF^{(2)}\subseteq\cF^{(1)}$ along which $P_w$ exists for all $w\in W(v)$.
Hence there is a sub-IP-ring $\cF^{(2)}\subseteq\cF^{(1)}$ along which $P_w$ exists for all $w\in W(v)$. Clearly $\norm{P_w}\le1$ and $P_e=I$. As $G$ is abelian, $P_w$ commutes with all $U_g$, and therefore the operators $P_w$ commute with each other. 
Let us fix $\cF^{(2)}$. We shall show that
\begin{equation}\label{eq:idem}
P_v^2=P_v .
\end{equation}
This will complete the proof. Indeed, by Lemma~\ref{lem:derived}(a) every $w\in W(v)$ is represented by a VIP-system $\widetilde w$ of degree at most $d$ with $W(\widetilde w)\le W(v)$ minimax, and all limits $P_{w'}$, $w'\in W(\widetilde w)$, exist along $\cF^{(2)}$. So \eqref{eq:idem} applies to $\widetilde w$, and $P_w$ is an orthogonal projection by Lemma~\ref{lem:proj}. To prove \eqref{eq:idem}, we may pass to sub-IP-rings, since this does not change $P_v$.

We shall use the following observation twice. Let $f\in\cH$, let $\cF'\subseteq\cF^{(2)}$ be a sub-IP-ring, and suppose that
\begin{equation}\label{eq:rigid}
IP-\lim_{\beta\in\cF',\,\beta>\alpha}\norm{U_{(D_\alpha v)(\beta)}f-f}=0\qquad\text{for every }\alpha\in\cF' .
\end{equation}
Then $P_v^2f=P_vf$. Indeed, let $g\in\cH$ and $\eps>0$, and let $N_0$ be such that $\abs{\ip{U_{v(\gamma)}f}g-\ip{P_vf}g}<\eps$ for $\gamma\in\cF'\cap\cF_{>N_0}$. Let $\alpha<\beta$ in $\cF'\cap\cF_{>N_0}$. Since $v(\alpha\cup\beta)=v(\alpha)v(\beta)(D_\alpha v)(\beta)$,
\[
\bigl|\ip{U_{v(\alpha)}U_{v(\beta)}f}g-\ip{P_vf}g\bigr|\le\norm{f-U_{(D_\alpha v)(\beta)}f}\,\norm g+\eps .
\]
Taking the IP-limit first in $\beta$ and then in $\alpha$ we get $\abs{\ip{P_v^2f}g-\ip{P_vf}g}\le\eps$.

If $d=1$, then $D_\alpha v$ is trivial, \eqref{eq:rigid} holds for all $f$, and $(A_1)$ follows.

\subsection{The inductive step}\label{sec:step}
Let $d\ge2$, assume $(A_{d-1})$, and let $v$ and $\cF^{(2)}$ be as above. If $w\in\Wl(v)$, then by Lemma~\ref{lem:derived}(a) we can apply $(A_{d-1})$ to a representative of $w$, and so $P_w$ is an orthogonal projection. Hence, along $\cF^{(2)}$,
\[
\norm{U_{w(\beta)}f-f}^2=2\norm f^2-2\re\ip{U_{w(\beta)}f}f\longrightarrow2\bigl(\norm f^2-\norm{P_wf}^2\bigr),
\]
and therefore
\begin{equation}\label{eq:fix}
P_wf=f\iff IP-\lim_{\beta\in\cF^{(2)}}\norm{U_{w(\beta)}f-f}=0\qquad(w\in\Wl(v),\ f\in\cH).
\end{equation}
Since the $U_g$ are unitary and commute, \eqref{eq:fix} shows that $\{w\in\Wl(v):P_wf=f\}$ is a subgroup of $\Wl(v)$ for every $f\in\cH$.

For a sub-IP-ring $\cF'\subseteq\cF^{(2)}$ let $W(\cF')=\langle[D_\alpha v]:\alpha\in\cF'\rangle\le\Wl(v)$. These groups are minimax. Choose a sub-IP-ring $\cF^{(3)}\subseteq\cF^{(2)}$ for which $m(W(\cF^{(3)}))$ is minimal, and put $W_0=W(\cF^{(3)})$. Then
\begin{equation}\label{eq:min}
m(W(\cF'))=m(W_0)\qquad\text{for every sub-IP-ring }\cF'\subseteq\cF^{(3)}.
\end{equation}

Apply Lemma~\ref{lem:decomp} to $\{P_w:w\in W_0\}$. By Lemma~\ref{lem:rank}(iv), $W_0$ has only countably many subgroups of finite index, so
\[
\cH=\cH_\infty\oplus\bigoplus_{[W_0:S]<\infty}\cE_S,
\]
where $\cH_\infty$ is the range of $E\{S:[W_0:S]=\infty\}$. As $P_v$ is bounded, it suffices to prove $P_v^2f=P_vf$ for $f$ in each of these spaces.

\smallskip
\emph{Finite index.} Let $f\in\cE_S$ with $[W_0:S]<\infty$. By Lemma~\ref{lem:derived}(b),(c), after re-indexing $\cF^{(3)}$, the map $\alpha\mapsto[D_\alpha v]S$ is a VIP-system with values in the finite group $W_0/S$. By Lemma~\ref{lem:finite} there is a sub-IP-ring $\cF'\subseteq\cF^{(3)}$ with $[D_\alpha v]\in S$ for all $\alpha\in\cF'$. Since $P_wf=f$ for $w\in S$, \eqref{eq:fix} gives \eqref{eq:rigid}, and hence $P_v^2f=P_vf$.

\smallskip
\emph{Infinite index.} Let $f\in\cH_\infty$. We show that $P_vf=0$, using the following proposition.

\begin{proposition}\label{prop:key}
Assume $(A_{d-1})$, and let $v$, $\cF^{(3)}$ and $W_0$ be as above. Let $\sigma$ be a finite Borel measure on $\Sub(W_0)$ which is concentrated on subgroups of infinite index. Then there is a sub-IP-ring $\cF'\subseteq\cF^{(3)}$ with
\[
IP-\lim_{\alpha\in\cF'}\sigma\{S\le W_0:[D_\alpha v]\in S\}=0 .
\]
\end{proposition}

The measure $\sigma_f$ is concentrated on subgroups of infinite index. With $\cF'$ as in Proposition~\ref{prop:key} for $\sigma=\sigma_f$, Lemma~\ref{lem:decomp} gives $\norm{P_{[D_\alpha v]}f}^2=\sigma_f\{S:[D_\alpha v]\in S\}\to0$ along $\cF'$. Put $x_\gamma=U_{v(\gamma)}f$ for $\gamma\in\cF'$, so that $w-\lim x_\gamma=P_vf$. For $\alpha\in\cF'$,
\[
c(\alpha)=IP-\lim_{\beta\in\cF',\,\beta>\alpha}\ip{x_{\alpha\cup\beta}}{x_\beta}=IP-\lim_{\beta\in\cF',\,\beta>\alpha}\ip{U_{v(\alpha)}U_{(D_\alpha v)(\beta)}f}f=\ip{U_{v(\alpha)}P_{[D_\alpha v]}f}f,
\]
and $\abs{c(\alpha)}\le\norm{P_{[D_\alpha v]}f}\,\norm f\to0$. By Lemma~\ref{lem:vdC}, $P_vf=0$. This proves \eqref{eq:idem} and $(A_d)$, once Proposition~\ref{prop:key} is established.

\subsection{Proof of Proposition~\ref{prop:key}}\label{sec:key}
Let $\varphi(\alpha)=[D_\alpha v]$ for $\alpha\in\cF^{(3)}$. After re-indexing, this is a $W_0$-valued VIP-system of degree at most $d-1$, and $W(\varphi)$ is minimax by Lemmas~\ref{lem:derived}(b),(c) and~\ref{lem:rank}(i).

\subsubsection*{An auxiliary representation}
Let $\cK$ be the Hilbert space of measurable families $F=(F_S)_{S\in\Sub(W_0)}$ with $F_S\in\ell^2(W_0/S)$ and $\norm F^2=\int\norm{F_S}^2\,d\sigma(S)<\infty$; measurability means that $S\mapsto F_S(gS)$ is measurable for every $g\in W_0$. Enumerate $W_0=\{g_1,g_2,\dots\}$ and let $B_j$ be the Borel set of those $S$ with $g_jS\ne g_iS$ for all $i<j$. Then $F\mapsto(F_S(g_jS)1_{B_j}(S))_j$ identifies $\cK$ with $\bigoplus_jL^2(B_j,\sigma)$; in particular $\cK$ is separable. Let $W_0$ act on $\cK$ by the unitary operators $(\pi(g)F)_S(x)=F_S(g^{-1}x)$, and let $\xi_S=\delta_{eS}$. Then
\begin{equation}\label{eq:pd}
\ip{\pi(g)\xi}\xi=\sigma\{S:g\in S\}\qquad(g\in W_0).
\end{equation}
By $(A_{d-1})$, applied to $\varphi$ and $\pi$, there is a sub-IP-ring $\cF'\subseteq\cF^{(3)}$ along which
\[
Q_w=WOT-\lim_{\beta\in\cF'}\pi(w(\beta))
\]
exists and is an orthogonal projection for every $w\in W(\varphi)$. From now on all IP-limits are taken along $\cF'$. By \eqref{eq:pd}, $\IPlim_\alpha\sigma\{S:\varphi(\alpha)\in S\}=\ip{Q_\varphi\xi}\xi=\norm\eta^2$, where $\eta=Q_\varphi\xi$. We assume $\eta\ne0$ and derive a contradiction.

\begin{lemma}\label{lem:kernel}
Let $w\in W(\varphi)$. For $\sigma$-almost every $S$, $Q_w$ acts on $\ell^2(W_0/S)$ either as $0$ or as convolution with the uniform probability measure on a finite subgroup $H_w(S)/S$ of $W_0/S$.
\end{lemma}

\begin{proof}
Let $k=Q_w\xi$. For Borel sets $B$ and $g\in W_0$,
\[
\int_Bk_S(gS)\,d\sigma(S)=IP-\lim_\beta\ip{\pi(w(\beta))\xi}{1_B\pi(g)\xi}\ge0,
\]
so $k_S\ge0$ for almost every $S$. Similarly, testing against $1_B\sum_{j\le n}1_{B_j}\pi(g_j)\xi$, whose fibres are indicator functions of finite sets of cosets, and letting $n\to\infty$, we get $\int_B\sum_xk_S(x)\,d\sigma\le\sigma(B)$ for all $B$; hence $\sum_xk_S(x)\le1$ for almost every $S$. Now $Q_w$ commutes with $\pi(W_0)$ and with multiplication by functions $h\in L^\infty(\sigma)$, so $(Q_wF)_S=k_S*F_S$ for $F=h\,\pi(g)\xi$. These vectors span a dense subspace of $\cK$, and both sides are continuous in $F$ by Young's inequality; hence the formula holds for all $F$. From $Q_w^2=Q_w$ we get $k_S*k_S=k_S$ almost everywhere. So the total mass of $k_S$ is $0$ or $1$. In the second case, let $M=\max k_S=k_S(x_0)$. From $M=\sum_yk_S(y)k_S(y^{-1}x_0)\le M$ we see that $k_S=M$ at the points $y^{-1}x_0$ with $k_S(y)>0$. Hence the support of $k_S$ is finite and $k_S$ is constant on it. The support is closed under multiplication, so it is a finite subgroup.
\end{proof}

Let $\Sigma=\{S:\eta_S\ne0\}$, so $\sigma(\Sigma)>0$. For almost every $S\in\Sigma$ put $H_S=H_\varphi(S)=\{g:\eta_S(gS)>0\}$, which depends measurably on $S$. Then $H_S/S$ is finite, $\eta_S$ is the uniform probability density on $H_S/S$, and
\begin{equation}\label{eq:gap}
\norm{\pi(g)\eta_S-\eta_S}^2=\begin{cases}0,&g\in H_S,\\ \kappa(S):=2\norm{\eta_S}^2>0,&g\in W_0\setminus H_S,\end{cases}
\end{equation}
since distinct cosets of $H_S$ are disjoint. For $w\in W(\varphi)$ put $\Sigma_w=\{S\in\Sigma:(Q_w\eta)_S=\eta_S\}$. Then $\Sigma_\varphi=\Sigma$ up to a null set, because $Q_\varphi\eta=\eta$.

\begin{lemma}\label{lem:three}
Let $w,w'\in W(\varphi)$, with representatives as in Lemma~\textup{\ref{lem:derived}(a)}.
\begin{enumerate}[label=\textup{(\alph*)}]
\item $\IPlim_\beta\sigma\{S\in\Sigma_w:w(\beta)\notin H_S\}=0$.
\item $\Sigma_w\cap\Sigma_{w'}\subseteq\Sigma_{ww'}$ up to a null set.
\item $\IPlim_\alpha\sigma(\Sigma_w\setminus\Sigma_{D_\alpha w})=0$.
\end{enumerate}
\end{lemma}

\begin{proof}
Since $\kappa>0$ on $\Sigma$ and $\sigma$ is finite, for every $\delta>0$ there is $\eps'>0$ such that, for measurable $Y\subseteq\Sigma$,
\begin{equation}\label{eq:abs}
\int_Y\kappa\,d\sigma\le\eps'\implies\sigma(Y)\le\delta .
\end{equation}

(a) As $Q_w$ commutes with multiplication operators, $\zeta=1_{\Sigma_w}\eta$ satisfies $Q_w\zeta=\zeta$, so $\norm{\pi(w(\beta))\zeta-\zeta}\to0$ as in \eqref{eq:fix}. By \eqref{eq:gap} the square of this norm is the integral of $\kappa$ over $\{S\in\Sigma_w:w(\beta)\notin H_S\}$. Now use \eqref{eq:abs}.

(b) Let $\zeta=1_{\Sigma_w\cap\Sigma_{w'}}\eta$. Then $\pi(w(\beta))\zeta\to\zeta$ and $\pi(w'(\beta))\zeta\to\zeta$ in norm, hence $\pi((ww')(\beta))\zeta\to\zeta$ and $Q_{ww'}\zeta=\zeta$.

(c) Let $\zeta=1_{\Sigma_w}\eta$ and $\delta>0$, let $\eps'$ be as in \eqref{eq:abs}, and let $9\eps^2\le\eps'$. Choose $N$ with $\norm{\pi(w(\gamma))\zeta-\zeta}<\eps$ for $\gamma\in\cF'\cap\cF_{>N}$. Let $\alpha\in\cF'\cap\cF_{>N}$ and $u=D_\alpha w$. Since $u(\beta)=w(\alpha\cup\beta)w(\alpha)^{-1}w(\beta)^{-1}$, we have $\norm{\pi(u(\beta))\zeta-\zeta}<3\eps$ for all $\beta>\alpha$ in $\cF'$, and so, by \eqref{eq:gap} and \eqref{eq:abs}, $\sigma\{S\in\Sigma_w:u(\beta)\notin H_S\}\le\delta$ for all these $\beta$. For $M\in\N$ let $Z=\{S\in\Sigma_w\setminus\Sigma_u:\abs{H_S/S}\le M\}$. The family $h_S=1_Z(S)1_{H_S/S}$ belongs to $\cK$, so
\begin{equation}\label{eq:half}
\sigma(Z)-\delta\le IP-\lim_\beta\sigma\{S\in Z:u(\beta)\in H_S\}=IP-\lim_\beta\ip{\pi(u(\beta))\xi}h=\int_Z\sum_{x\in H_S/S}(Q_u\xi)_S(x)\,d\sigma(S).
\end{equation}
We claim that the integrand is at most $\frac12$ almost everywhere. By Lemma~\ref{lem:kernel} it is $0$ if $Q_u$ vanishes on the fibre over $S$, and otherwise it equals $[H_u(S):H_u(S)\cap H_S]^{-1}$. In the latter case $H_u(S)\not\subseteq H_S$, because $H_u(S)\subseteq H_S$ would give $(Q_u\eta)_S=\eta_S$, that is, $S\in\Sigma_u$. This proves the claim, and \eqref{eq:half} gives $\sigma(Z)\le2\delta$. Letting $M\to\infty$ we obtain $\sigma(\Sigma_w\setminus\Sigma_{D_\alpha w})\le2\delta$ for all $\alpha\in\cF'\cap\cF_{>N}$.
\end{proof}

\subsubsection*{Construction of an IP-ring}
We construct $\delta_1<\delta_2<\cdots$ in $\cF'$ and measurable sets $\Sigma=Y_0\supseteq Y_1\supseteq\cdots$ with $\sigma(Y_{n-1}\setminus Y_n)\le2^{-n-1}\sigma(\Sigma)$ for $n\ge1$ such that, with $\Phi_n=\FU(\delta_1,\dots,\delta_n)$ and
\[
\cD_n=\{\varphi\}\cup\{D_{\alpha_r}\cdots D_{\alpha_1}\varphi:r\ge1,\ \alpha_1<\dots<\alpha_r\text{ in }\Phi_n\},
\]
almost every $S\in Y_n$ satisfies
\begin{enumerate}[label=(\roman*)]
\item $\varphi(\alpha)\in H_S$ for all $\alpha\in\Phi_n$;
\item $S\in\Sigma_w$ for all $w\in\cD_n$.
\end{enumerate}
For $n=0$, with $\Phi_0=\emptyset$, this holds since $\Sigma_\varphi=\Sigma$. Suppose that $\delta_1,\dots,\delta_n$ and $Y_n$ have been constructed. As $\cD_n$ is finite, (ii) and Lemma~\ref{lem:three}(a),(c) allow us to choose $\delta=\delta_{n+1}>\delta_n$ in $\cF'$ and $Y_{n+1}\subseteq Y_n$ with $\sigma(Y_n\setminus Y_{n+1})\le2^{-n-2}\sigma(\Sigma)$ such that
\[
w(\delta)\in H_S\quad\text{and}\quad S\in\Sigma_{D_\delta w}\qquad\text{for all }w\in\cD_n\text{ and almost all }S\in Y_{n+1}.
\]
For (i), note that $\varphi(\delta)\in H_S$ and, for $\alpha\in\Phi_n$, $\varphi(\alpha\cup\delta)=\varphi(\alpha)\,\varphi(\delta)\,(D_\alpha\varphi)(\delta)\in H_S$. For (ii), observe that in a new element $D_{\alpha_r}\cdots D_{\alpha_1}\varphi$ of $\cD_{n+1}$ only $\alpha_r$ involves $\delta$. It is therefore of the form $D_\delta u$ with $u\in\cD_n$, or $D_{\alpha\cup\delta}u$ with $u,D_\alpha u\in\cD_n$ and $\alpha\in\Phi_n$. In the first case $S\in\Sigma_{D_\delta u}$ by construction. In the second case $D_{\alpha\cup\delta}u=D_\alpha u\cdot D_\delta u\cdot D_\delta D_\alpha u$ by Lemma~\ref{lem:deriv}(b), and $S\in\Sigma_{D_{\alpha\cup\delta}u}$ by Lemma~\ref{lem:three}(b).

Now $\sigma(\bigcap_nY_n)\ge\frac12\sigma(\Sigma)>0$. Pick $S\in\bigcap_nY_n$ outside the countably many exceptional null sets and with $[W_0:S]=\infty$, and let $\cF''=\FU(\delta_i)_{i\ge1}$. By (i), $\varphi(\alpha)\in H_S$ for all $\alpha\in\cF''$, that is, $W(\cF'')\le H_S$. Since $H_S/S$ is finite and $[W_0:S]=\infty$, Lemma~\ref{lem:rank}(iii) gives
\[
m(W(\cF''))\le m(H_S)=m(S)<m(W_0),
\]
which contradicts \eqref{eq:min}. Hence $\eta=0$. This proves Proposition~\ref{prop:key} and Theorem~\ref{thm:A}.\qed

\begin{remark}\label{rem:atomic}
If $\Wl(v)$ has \CS, then $\Sub(W_0)$ is countable, all measures $\sigma_f$ are atomic, and Proposition~\ref{prop:key} is not needed. Indeed, let $f\in\cE_S$ with $[W_0:S]=\infty$. By Hindman's theorem there is a sub-IP-ring $\cF'\subseteq\cF^{(3)}$ such that either $[D_\alpha v]\in S$ for all $\alpha\in\cF'$ or $[D_\alpha v]\notin S$ for all $\alpha\in\cF'$. The first case is impossible by \eqref{eq:min}, and in the second $P_{[D_\alpha v]}f=0$ for all $\alpha\in\cF'$, so $P_vf=0$ by Lemma~\ref{lem:vdC}. Proposition~\ref{prop:cubic} below shows that \CS{} fails already for $v=n^3$ in $\Zp$.
\end{remark}

\section{Khintchine recurrence}\label{sec:khin}

\subsection{Proof of Corollary~\ref{cor:B}}
Let $(U_gf)(x)=f(T_gx)$. Then $U_g1=1$ and $\mu(A\cap T_g^{-1}A)=\ip{U_g1_A}{1_A}$. If $L^2(\mu)$ is separable, let $\cF^{(2)}\subseteq\cF^{(1)}$ and $P_v$ be as in Theorem~\ref{thm:A}. Then $P_v1=1$, and, exactly as in the derivation of Theorem~\ref{thm:Kh} from von Neumann's theorem, for every $A\in\cB$
\[
IP-\lim_{\alpha\in\cF^{(2)}}\mu(A\cap T_{v(\alpha)}^{-1}A)=\ip{P_v1_A}{1_A}=\norm{P_v1_A}^2\ge\abs{\ip{P_v1_A}1}^2=\mu(A)^2 .
\]
In general, fix $A$, $\eps$ and $\cF^{(1)}$, and let $G_0$ be the countable group generated by the values of $v$. The closed linear span of $\{1\}\cup\{U_g1_A:g\in G_0\}$ is separable and $G_0$-invariant, and regarding $v$ as a $G_0$-valued system does not change $W(v)$. The argument above, applied to $G_0$ on this space, gives $\alpha\in\cF^{(1)}$ with $\mu(A\cap T_{v(\alpha)}^{-1}A)>\mu(A)^2-\eps$.\qed

\subsection{Polynomials over rings: proof of Theorem~\ref{thm:C}}
Let $R$ be a commutative ring; we write $(R,+)$ and the corresponding groups of germs additively. Let $(r_i)$ be a sequence in $R^k$ and $n(\alpha)=\sum_{i\in\alpha}r_i$. If $h\in R[x_1,\dots,x_k]$ has degree at most $j$ and $h(0)=0$, then for $\alpha<\beta$
\begin{equation}\label{eq:poly}
(D_\alpha(h\circ n))(\beta)=h_\alpha(n(\beta)),\qquad h_\alpha(y)=h(n(\alpha)+y)-h(n(\alpha))-h(y).
\end{equation}
Here $h_\alpha\in R[x_1,\dots,x_k]$, $h_\alpha(0)=0$, $\deg h_\alpha\le j-1$, and $h_\alpha=0$ if $j\le1$. Hence $v=q\circ n$ is a VIP-system of degree at most $\max(1,\deg q)$, and all elements of $W(v)$ are germs of maps $h\circ n$ with $h(0)=0$ and $\deg h\le\deg q$.

(i) By the last statement, $W(v)$ is a subgroup of a homomorphic image of $R^{\mathcal M}$, where $\mathcal M$ is the finite set of non-constant monomials of degree at most $\deg q$. Since $(R,+)$ is minimax, so is $W(v)$. The map $[u]\mapsto[T\circ u]$ is a homomorphism on germs which commutes with all $D_\alpha$, so the derived group of $\alpha\mapsto T_{v(\alpha)}$ is a quotient of $W(v)$ and is minimax. By Corollary~\ref{cor:B} there is $\alpha\in\cF$ with $\mu(A\cap T_{q(n(\alpha))}^{-1}A)>\mu(A)^2-\eps$.

(ii) Let $\FU(\gamma_i)_{i\ge1}$ be an IP-ring and $l(\beta)=\sum_{i\in\beta}n(\gamma_i)$. We have to show that $W(\rho\circ q\circ l)$ is not finitely generated. Every value of $l$ has the form
\[
l(\beta)=k_\beta p^{-M_\beta},\qquad M_\beta=\max\bigcup_{i\in\beta}\gamma_i,\quad k_\beta\equiv1\!\!\pmod p .
\]
The homomorphism $\Theta\colon a\mapsto[\rho\circ(a\,l)]$ from $\Zp$ into the group of germs is injective. This is clear for $\rho=\mathrm{id}$, since $l$ does not vanish. If $\rho$ is the quotient map and $a=r/p^t$ with $r\in\Z$ satisfies $a\,l(\beta)=rk_\beta p^{-t-M_\beta}\in\Z$ for all $\beta$ in a tail, then $p^{t+M_\beta}\mid r$ for arbitrarily large $M_\beta$, so $r=0$.

Let $j=\deg q\ge2$ and let $c\ne0$ be the leading coefficient of $q$. The derivative of order $j-1$ picks out the terms of $q(l(\beta_1)+\dots+l(\beta_{j-1})+l(\beta))$ in which all $j$ variables occur, so $D_{\beta_{j-1}}\cdots D_{\beta_1}(q\circ l)=j!\,c\,l(\beta_1)\cdots l(\beta_{j-1})\,l$. Hence $W(\rho\circ q\circ l)$ contains the elements $\Theta\bigl(j!\,c\,l(\beta_1)\cdots l(\beta_{j-1})\bigr)$ for all $\beta_1<\dots<\beta_{j-1}$. The arguments of $\Theta$ here are rational numbers with unbounded powers of $p$ in the denominator, so they do not generate a finitely generated group. As $\Theta$ is injective, $W(\rho\circ q\circ l)$ is not finitely generated.\qed

\medskip
For $q(x)=x^2$ the group $\Wl(v)$ is a quotient of a subgroup of $\Zp$. Every subgroup of $\Zp$ is cyclic or of the form $m\Zp$, so $\Wl(v)$ has \CS{} and Remark~\ref{rem:atomic} applies. This is no longer true in degree $3$.

\begin{proposition}\label{prop:cubic}
Let $n(\alpha)=\sum_{i\in\alpha}p^{-i}$ and $v(\alpha)=n(\alpha)^3\in\Zp$. Then $\Wl(v)$ contains a subgroup isomorphic to $\Zp^2$. In particular, $\Wl(v)$ does not have \CS.
\end{proposition}

\begin{proof}
We have $D_\alpha v=3n(\alpha)n^2+3n(\alpha)^2n$ and $D_\gamma D_\alpha v=6n(\alpha)n(\gamma)n$. The homomorphism $\theta(a,b)=[an^2+bn]$ on $\Zp^2$ is injective: if $\theta(a,b)=0$, then applying $D_\gamma$ gives $[2an(\gamma)n]=0$, so $a=0$ and then $b=0$. Let $V=\theta^{-1}(\Wl(v))$. Taking $\alpha=\{i\}$, $\gamma=\{j\}$ with $i<j$ we get $(0,6p^{-(i+j)})\in V$, so $\{0\}\times6\Zp\subseteq V$. Moreover $2\cdot(3p^{-i},3p^{-2i})\in V$, and hence $(6p^{-i},0)\in V$ for all $i$. Thus $6\Zp\times6\Zp\subseteq V$. The last assertion follows from Proposition~\ref{prop:CS}.
\end{proof}

\subsection{Proof of Corollary~\ref{cor:density}}\label{sec:density}
We use the following version of Furstenberg's correspondence principle \cite{Fu81}. \emph{Let $G$ be a countable abelian group and $E\subseteq G$. Then there are a measure preserving $G$-action $(T_g)$ on a probability space $(X,\cB,\mu)$ and $A\in\cB$ with $\mu(A)=d^*(E)$ and}
\begin{equation}\label{eq:corr}
d^*\bigl(E\cap(E-g)\bigr)\ge\mu(A\cap T_g^{-1}A)\qquad(g\in G).
\end{equation}
For the reader's convenience we recall the proof. It is well known that $d^*(B)=\max_mm(1_B)$ for $B\subseteq G$, where $m$ runs over the invariant means on $\ell^\infty(G)$. Choose $m$ with $m(1_E)=d^*(E)$. Let $X=\{0,1\}^G$, let $(T_gx)(h)=x(h+g)$, and let $\mu$ be the $T$-invariant Borel probability measure on $X$ which represents the functional $\phi\mapsto m\bigl(g\mapsto\phi(T_g1_E)\bigr)$ on $C(X)$. If $A=\{x:x(0)=1\}$, then $T_g1_E\in A$ if and only if $g\in E$. Hence $\mu(A)=m(1_E)=d^*(E)$ and $\mu(A\cap T_g^{-1}A)=m(1_{E\cap(E-g)})\le d^*(E\cap(E-g))$.

Since minimax groups are countable, we can apply \eqref{eq:corr} with $G=(R,+)$ and $g=q(r)$, and Corollary~\ref{cor:density} follows from Theorem~\ref{thm:C}(i).

To obtain the special case stated in the introduction, let $N\in\N$ and consider the sequence $(p^{-i})_{i>N}$ in $\Zp$. The sums $\sum_{i\in\alpha}p^{-i}$, $\alpha\in\cF$, are pairwise distinct, and $q$ has only finitely many zeros. Hence, increasing $N$ if necessary, we may assume that $q$ does not vanish at any of these sums with $\min\alpha>N$. Corollary~\ref{cor:density} with $\eps=d^*(E)^2$ now gives $\alpha$ with $\min\alpha>N$ and $d^*\bigl(E\cap(E-q(\sum_{i\in\alpha}p^{-i}))\bigr)>0$, and any $x$ in this intersection is as required.\qed

\begin{remark}
Since finite intersections of IP$^*$ sets are IP$^*$, Theorem~\ref{thm:C}(i) and Corollary~\ref{cor:density} hold simultaneously for finitely many polynomials, systems and sets. For example, given $E_1,\dots,E_s\subseteq R$ and $q_1,\dots,q_s\in R[x_1,\dots,x_k]$ with $q_j(0)=0$, the set of $r\in R^k$ with $d^*(E_j\cap(E_j-q_j(r)))>d^*(E_j)^2-\eps$ for all $j$ is IP$^*$ and, in particular, syndetic in $R^k$.
\end{remark}

\subsection{Failure of recurrence}\label{sec:sharp}
We now turn to the examples promised in the introduction. The idea is very simple. If $q$ is a polynomial over $\F_p$ which vanishes only at the origin and $X_\alpha,Y_\alpha$ are independent and uniformly distributed on $\F_p$, then $q(X_\alpha,Y_\alpha)$ vanishes with probability $p^{-2}$, which is smaller than what one would expect of a random element of $\F_p$.

\begin{proposition}\label{prop:sharp}
Let $p$ be a prime and let $\Gamma$ be an infinite elementary abelian $p$-group, or let $p=2$ and let $\Gamma$ be a free abelian group of infinite rank. Then there are a VIP-system $v\colon\cF\to G$ into an abelian group with $W(v)$ isomorphic to a subgroup of $\Gamma$, a measure preserving action of $G$ on a probability space $(X,\cB,\mu)$, and $A\in\cB$ with
\[
\mu(A)=\frac1p\qquad\text{and}\qquad\mu(A\cap T_{v(\alpha)}^{-1}A)=\frac1{p^3}<\mu(A)^2\quad\text{for all }\alpha\in\cF .
\]
\end{proposition}

\begin{proof}
\emph{Elementary abelian groups.} Let $x_i,y_i$ $(i\in\N)$ be independent random variables on a standard probability space $(\Omega,\nu)$, uniformly distributed on $\F_p$, and let $X_\alpha=\sum_{i\in\alpha}x_i$ and $Y_\alpha=\sum_{i\in\alpha}y_i$. Let $G$ be the additive group of the ring of measurable functions $\Omega\to\F_p$ (modulo null sets), and put
\[
v(\alpha)=q(X_\alpha,Y_\alpha),\qquad q(x,y)=1-(1-x^{p-1})(1-y^{p-1}).
\]
Since $q(0,0)=0$, \eqref{eq:poly} shows that $v$ is a VIP-system of degree at most $2(p-1)$. Let $G$ act on $X=\Omega\times\F_p$, with the product of $\nu$ and the uniform measure, by $T_g(\omega,s)=(\omega,s+g(\omega))$, and let $A=\Omega\times\{0\}$. As $q(x,y)=0$ only for $(x,y)=(0,0)$, and $(X_\alpha,Y_\alpha)$ is uniformly distributed on $\F_p^2$ for every $\alpha\in\cF$,
\[
\mu(A\cap T_{v(\alpha)}^{-1}A)=\frac1p\,\nu\{v(\alpha)=0\}=\frac1p\cdot\frac1{p^2}.
\]
The countable group $W(v)$ has exponent $p$, and by Corollary~\ref{cor:B} it is infinite. So it is isomorphic to a subgroup of $\Gamma$.

\emph{Free abelian groups.} Let $x_i,y_i$ be independent and uniformly distributed on $\{0,1\}\subset\Z$, and define $X_\alpha,Y_\alpha$ as before, but as $\Z$-valued functions. Let $G$ be the additive group of bounded measurable functions $\Omega\to\Z$ (modulo null sets), let $v(\alpha)=X_\alpha+Y_\alpha+X_\alpha Y_\alpha$, and let $G$ act on $\Omega\times\Z/2\Z$ by $T_g(\omega,s)=(\omega,s+g(\omega)\bmod2)$. Modulo $2$ this is the previous example with $p=2$, so the same computation applies. It remains to show that $W(v)$ is free abelian. We have
\[
(D_\alpha v)(\beta)=X_\alpha Y_\beta+Y_\alpha X_\beta ,
\]
which is additive in $\alpha$ and in $\beta$. Hence $\Wl(v)$ is generated by the germs $e_i=[D_{\{i\}}v]$. These are independent: if $\sum_{i\in I}c_ie_i=0$ with $I$ finite, then for $\beta$ in a tail $(\sum_{i\in I}c_ix_i)Y_\beta+(\sum_{i\in I}c_iy_i)X_\beta=0$ almost everywhere, and restricting to the event $\{X_\beta=0,\,Y_\beta=1\}$, which has positive probability and is independent of $(x_i,y_i)_{i\in I}$, we get $\sum_{i\in I}c_ix_i=0$ almost everywhere, so all $c_i=0$. Finally, if $k[v]\in\Wl(v)$, then $kv$ agrees on a tail with a map that is additive in $\beta$, so $kD_\alpha v=0$ for all $\alpha$ in a tail, and $k=0$. Thus $W(v)=\Wl(v)\oplus\Z[v]$ is free abelian of countably infinite rank.
\end{proof}

\begin{remark}\label{rem:sharp}
(a) For $p=2$ and elementary abelian groups, Proposition~\ref{prop:sharp} is a simplified form of a result of Zelada \cite{Ze26}, who constructs such polynomial maps on $\F_2^\omega$ for weakly mixing actions.

(b) In the case of elementary abelian $2$-groups, let $G$ act on $L^2(\Omega,\nu)$ by $U_gf=(-1)^gf$. If $f,h$ depend on finitely many of the variables $x_i,y_i$ and $\min\alpha$ is large, then $\ip{U_{v(\alpha)}f}h=(\frac14-\frac34)\ip fh$. So $\WOTlim U_{v(\alpha)}=-\frac12I$ along every IP-ring; the limit is neither a projection nor even a positive operator. Compare the counterexample in \cite{BFM96}.

(c) If $\Gamma$ has infinite torsion-free rank, it contains a free abelian group of infinite rank, and if $\Gamma$ has infinite $p$-rank, it contains an infinite elementary abelian $p$-group. So for such $\Gamma$ Khintchine recurrence fails along some VIP-system with derived group embeddable in $\Gamma$.
\end{remark}

\section{Partition regularity}\label{sec:PR}

In this section a \emph{$G$-system} is a probability space $(X,\cB,\mu)$ with a measure preserving action $(T_g)_{g\in G}$ of an abelian group $G$. We allow VIP-systems $v\colon\cF_{>N}\to G$ defined on a tail; in the definition of niceness $\alpha$ then ranges over $R\cap\cF_{>N}$.

\begin{lemma}\label{lem:functional}
Let $v\colon\cF_{>N}\to G$ be a map. A set $R\subseteq\cF$ is not nice for $v$ if and only if there exist a $G$-system $(X,\cB,\mu,(T_g))$, a measurable $f\colon X\to[-1,1]$ with $\int f\,d\mu=0$, and $\eps>0$ such that
\begin{equation}\label{eq:neg}
\int f\cdot(f\circ T_{v(\alpha)})\,d\mu\le-\eps\qquad\text{for all }\alpha\in R\cap\cF_{>N}.
\end{equation}
\end{lemma}

\begin{proof}
If $A$ and $\eps$ witness that $R$ is not nice, take $f=1_A-\mu(A)$. Conversely, given $f$ and $\eps$ as in \eqref{eq:neg}, we have $v(\alpha)\ne e$ for $\alpha\in R\cap\cF_{>N}$, since $\int f^2\,d\mu\ge0$. Let $\Omega=[0,1]^G$ with the product $\nu$ of Lebesgue measures and the shift $(S_g\omega)(h)=\omega(hg)$, and in the $G$-system $(X\times\Omega,\mu\otimes\nu,(T_g\times S_g))$ let $A=\{(x,\omega):\omega(e)\le\frac12(1+f(x))\}$. Then $(\mu\otimes\nu)(A)=\frac12$. For $\alpha\in R\cap\cF_{>N}$ the coordinates $\omega(e)$ and $\omega(v(\alpha))$ are independent, so
\[
(\mu\otimes\nu)\bigl(A\cap(T_{v(\alpha)}\times S_{v(\alpha)})^{-1}A\bigr)=\int\frac{1+f}2\cdot\frac{1+f\circ T_{v(\alpha)}}2\,d\mu\le\frac14-\frac\eps4 .\qedhere
\]
\end{proof}

The next proposition is due to Chapman \cite{Ch26} for $\Z$-actions; see \cite{FR26} for countable groups. Niceness of $R$ for $v$ depends only on the set $v(R)\subseteq G$, so no property of $v$ is used. We include the short argument for completeness.

\begin{proposition}\label{prop:PRfixed}
If $R_1$ and $R_2$ are not nice for $v\colon\cF_{>N}\to G$, then $R_1\cup R_2$ is not nice for $v$.
\end{proposition}

\begin{proof}
By Lemma~\ref{lem:functional} there are $\eps\in(0,1]$, $G$-systems $(X_k,\cB_k,\mu_k,(T_g^{(k)}))$ and mean-zero functions $f_k\colon X_k\to[-1,1]$, $k=1,2$, whose correlations $a_k(\alpha)=\int f_k\cdot(f_k\circ T^{(k)}_{v(\alpha)})\,d\mu_k\in[-1,1]$ satisfy $a_k(\alpha)\le-\eps$ for $\alpha\in R_k\cap\cF_{>N}$. Choose $d\ge1$ with $(1-\eps)^d<d\eps$ and put
\[
P(s,t)=s(1+t)^d+t(1+s)^d+\tfrac\eps2st(s+t)=\sum_{(i,j)\in I}c_{ij}s^it^j,
\]
where $I\subset\Z_{\ge0}^2\setminus\{(0,0)\}$ is finite and all $c_{ij}>0$. We claim that $P<0$ on $K=\{(s,t)\in[-1,1]^2:\min(s,t)\le-\eps\}$. By symmetry, let $s\le-\eps$. If $t\le0$, all three terms are $\le0$; the first is negative if $t>-1$, and the third is negative if $t=-1$. If $t>0$, then $(1+t)^d\ge1+dt$, $0\le1+s\le1-\eps$ and $\abs{st(s+t)}\le2$, so
\[
P(s,t)\le-\eps(1+dt)+t(1-\eps)^d+\eps=t\bigl((1-\eps)^d-d\eps\bigr)<0 .
\]
By compactness $P\le-\delta$ on $K$ for some $\delta>0$.

Let $C=\sum c_{ij}$, let $X$ be the disjoint union of the $G$-systems $X_1^i\times X_2^j$, $(i,j)\in I$, with weights $c_{ij}/C$ and diagonal actions, and let $f=f_1^{\otimes i}\otimes f_2^{\otimes j}$ on $X_1^i\times X_2^j$. Then $f$ has values in $[-1,1]$ and mean $0$, and for $\alpha\in(R_1\cup R_2)\cap\cF_{>N}$ we have $(a_1(\alpha),a_2(\alpha))\in K$, so its correlation at $v(\alpha)$ is $C^{-1}P(a_1(\alpha),a_2(\alpha))\le-\delta/C$. Now apply Lemma~\ref{lem:functional}.
\end{proof}

The \emph{pairing} of $v_1\colon\cF_{>N_1}\to G_1$ and $v_2\colon\cF_{>N_2}\to G_2$ is $(v_1,v_2)\colon\cF_{>\max(N_1,N_2)}\to G_1\times G_2$. The following result contains Theorem~\ref{thm:D}.

\begin{theorem}\label{thm:PRclass}
Let $\cC$ be a class of VIP-systems into abelian groups which is closed under pairing. If $R$ is $\cC$-nice and $R=R_1\cup\dots\cup R_r$, then some $R_i$ is $\cC$-nice. The class of FVIP-systems and the class of VIP-systems with minimax derived group are closed under pairing.
\end{theorem}

\begin{proof}
By induction, it suffices to show that if $R_1$ and $R_2$ are not $\cC$-nice, then neither is $R_1\cup R_2$. Let $v_k\in\cC$ be a system with values in $G_k$ for which $R_k$ is not nice. Then $v=(v_1,v_2)\in\cC$. Letting $G_1\times G_2$ act on $G_k$-systems through the coordinate projections, we see that $R_1$ and $R_2$ are not nice for $v$. By Proposition~\ref{prop:PRfixed}, $R_1\cup R_2$ is not nice for $v$.

For the last statement, derivatives of $(v_1,v_2)$ are computed coordinatewise, so $(v_1,v_2)$ is a VIP-system and $W((v_1,v_2))$ embeds into $W(v_1)\times W(v_2)$. The latter group is finitely generated (minimax) if both factors are, and these properties pass to subgroups.
\end{proof}

\begin{remark}\label{rem:PR}
(a) It is important here that the hypothesis of Theorem~\ref{thm:A} is stable under products. By Proposition~\ref{prop:CS}, a product of two groups with \CS{} need not have \CS, so the proof does not apply to the class of VIP-systems whose derived group has \CS.

(b) If $R$ contains an IP-ring, Theorem~\ref{thm:D} follows from Hindman's theorem and Corollary~\ref{cor:B}. Its content therefore concerns $\cC$-nice sets that contain no IP-ring. We do not know a description of these sets.

(c) By Corollary~\ref{cor:B}, $\cF$ is nice for every VIP-system with minimax derived group, but by Proposition~\ref{prop:sharp} it is not nice for every VIP-system.
\end{remark}

\section{Open problems}\label{sec:open}

We conclude with some questions which are suggested by the results of this paper. The hypothesis that $W(v)$ is minimax is used in the proof of Theorem~\ref{thm:A} to split off the countably many subgroups of finite index and, more essentially, at the end of Section~\ref{sec:key}, where a subgroup of infinite index must have strictly smaller rank. For groups such as $\Q$, no rank with this property and with values in $\N$ is available. By Remark~\ref{rem:sharp}(c), finiteness of the torsion-free rank and of all $p$-ranks is necessary.

\begin{question}\label{q:rank}
Let $\Gamma$ be an abelian group of finite torsion-free rank and finite $p$-rank for every prime $p$. Does the conclusion of Theorem~\ref{thm:A}, or at least that of Corollary~\ref{cor:B}, hold for all VIP-systems $v$ with $W(v)$ isomorphic to a subgroup of $\Gamma$? What happens for $\Gamma=\Q$, $\Gamma=\Q/\Z$ and $\Gamma=\bigoplus_p\Z/p\Z$?
\end{question}

In the terminology of the introduction, a positive answer (for Corollary~\ref{cor:B}) would imply that $\Gamma$ is good if and only if it has finite torsion-free rank and finite $p$-rank for every $p$.

Since Theorem~\ref{thm:FVIP} is an important ingredient in the theory of multiple recurrence for FVIP-systems \cite{BM00, McC05}, and multiple recurrence along polynomials over integral domains is known in various forms \cite{BLM05}, it is natural to ask the following.

\begin{question}
Let $R$ be a commutative ring whose additive group is minimax, let $q_1,\dots,q_s\in R[x]$ with $q_j(0)=0$, and let $(T_r)_{r\in R}$ be a measure-preserving action of $(R,+)$ on $(X,\cB,\mu)$. Is it true that for every $A\in\cB$ with $\mu(A)>0$ the set
\[
\{r\in R:\mu(A\cap T_{q_1(r)}^{-1}A\cap\dots\cap T_{q_s(r)}^{-1}A)>0\}
\]
is IP$^*$?
\end{question}

\begin{question}
Zorin-Kranich \cite{ZK12, ZK13} extended the FVIP projection theorem to nilpotent groups, using VIP-systems adapted to filtrations. Can Lemma~\ref{lem:decomp}, Proposition~\ref{prop:key} and the induction on the minimax rank be combined with his framework to treat nilpotent VIP-systems whose derived groups are not finitely generated?
\end{question}

\subsection{Acknowledgments}

The second author of this paper is supported by the University Research Scholarship of the University of Kalyani with reference no.: 1F-7/URS/Mathematics/2023/S-502.

\end{document}